\documentclass{article}
\usepackage{amsfonts, amssymb, amsmath}
\newtheorem{theorem}{Theorem}[section]
\newtheorem{corollary}{Corollary}[section]
\newtheorem{lemma}{Lemma}[section]

\newcommand{\hateq}{\mathrel{\widehat{=}}}

\usepackage{xcolor}
\usepackage{geometry}
\def\biaoti#1#2{{
 \vspace*{0.3cm}
 \begin{center}\LARGE\bf #1\end{center}
 \vspace*{-0.2cm}
 \begin{center}
 \large\bf #2
 \end{center}}}

\def\dab#1#2{\noindent {{\small\bf Abstract~~}}{{\small #1}}
 \vskip 0.1cm
 \noindent{{\small\bf Key words~~}}{{\small #2}}
 \vskip 0.1cm }

\def\rf#1#2{\parindent=0pt\hangindent=0.6cm\hangafter=1\small
 \parbox[t]{0.6cm}{[#1]}#2\par}
\def\rfne{\vskip 0.5cm \centerline{\bf References} \vskip 0.5cm
 \parindent 0pt}

\numberwithin{equation}{section}
\begin{document}

\biaoti{Strong limit theorems for pairwise NQD random variables with general\\ moment conditions}
{Yongfeng Wu$^{\mathrm{a}}$, Andrei Volodin$^{\mathrm{b},}$\footnote{Corresponding author E-mail address: andrei@uregina.ca.}}

\begin{center}
$^{\mathrm{a}}$School of Big Data and Statistics, Tongling University, \\ Anhui, Tongling, 244000, China
\end{center}

\begin{center}
$^{\mathrm{b}}$Department of Mathematics and Statistics, University of Regina,\\ Regina, Saskatchewan, Canada S4S 0A2
\end{center}

\dab{The authors investigate strong limit theorems for pairwise negatively quadrant dependent (NQD) random variables. They obtain some new results on the complete convergence and complete moment convergence for pairwise NQD random variables with general moment conditions. The results in this study extend and improve the corresponding ones in the existing literature.}
{Complete convergence; Complete moment convergence; Pairwise NQD random variable; General moment condition}


\section{Introduction}
\label{s1}
The concept of pairwise negatively quadrant dependent (NQD) random variables was introduced by Lehmann (1966). 

\noindent{\bf Definition 1.1.} Two random variables $X$ and $Y$ are said to be {\it NQD} if
\[ {\mathbb P}(X \leq x, Y\leq y) \leq {\mathbb P}(X \leq x) {\mathbb P}(Y \leq y) \mbox{ for all } x \mbox{ and } y. \] 

A sequence of random variables $\{X_n, n \ge 1\}$ is said to be {\it pairwise NQD} if every pair of random variables in the sequence are NQD.

The family of pairwise NQD random variables is highly extensive, including not only classic subclasses like negatively associated (NA, see Joag-Dev and Proschan 1983) and linearly negatively quadrant dependent (LNQD, see Newman 1984) random variable sequences, but also some practical examples such as sequences of independent random variables and certain classes of negatively dependent random variables arising from statistical sampling or reliability analysis.

Sung (2013) presented the following strong laws of large numbers for pairwise independent identically distributed random variables.
\begin{theorem}\label{t11} Let $\{b_n, n \ge 1\}$ be a sequence of positive constants with $b_n/n \uparrow \infty$. Let $\{X_n, n \ge 1\}$ be a sequence of pairwise independent identically distributed random variables. Then the following statements are equivalent: 
\begin{align*} 
& \sum_{n=1}^{\infty}{\mathbb P}(|X| > b_n)<\infty, \quad\frac{1}{b_n}\sum_{k=1}^n X_k \stackrel{a.s.}{\longrightarrow} 0, \quad\frac{1}{b_n}\sum_{k=1}^n |X_k|\stackrel{a.s.}{\longrightarrow} 0, 
\end{align*} 
where $\stackrel{a.s.}{\longrightarrow}$ denotes the almost surely convergence. 
\end{theorem} 

Some scholars attempted to discuss the limit behaviours for sequence of random variables with the first of the aforementioned condition and obtained some significant results. Liao and Rosalsky (2013) investigated some strong laws for normed weighted sums of stochastically dominated Banach space valued random elements. Shen et al. (2014), Xiao and Qiu (2020) generalized Theorem \ref{t11} to the case of pairwise NQD random variables without adding any extra conditions. Chen and Sung (2016) studied the strong laws of large numbers for weighted sums of random variables which is stochastically dominated by a random variable. It is worth pointing out that no conditions were imposed on the joint distributions of the sequence in Chen and Sung (2016). Miao et al. (2022) considered more general dependent random sequences and established some theorems the strong law of large numbers and complete convergence.

The sequence $\{b_n, n \ge 1\}$ was assumed to satisfy the condition $b_n/n\uparrow\infty$ in most of above literature. However, the condition $b_n/n \uparrow \infty$ excluded the case $b_n=n^{1/r}$ for some $1<r<2$ in Marcinkiewicz-Zygmund strong law of large numbers. Therefore, it is interesting to investigate the strong limit theorems for sequences of random variables by considering more general sequence $\{b_n, n \ge 1\}$.

For two sequences of positive constants $\{a_n, n \ge 1\}$ and $\{b_n, n \ge 1\}$, symbols $a_n=O(b_n)$ and $a_n=o(b_n)$ stand for $\lim_{n\to \infty} a_n/b_n \in(0, \infty)$ and $\lim_{n\to \infty} a_n/b_n = 0$, respectively. 

Shi et al. (2024) established the following interesting strong laws of large numbers for pairwise NQD random variables with some general moment conditions.
\begin{theorem}\label{t12} Let $\{X, X_n, n \ge 1\}$ be a sequence of pairwise NQD identically distributed random variables with ${\mathbb E}|X|<\infty$. Let $\{b_n, n \ge 1\}$ be a sequence of constants satisfying $b_0=0, 0<b_n/\log n\uparrow\infty,\,b_{n+1}/b_n=O(1)$,
\begin{equation} 
\label{e11} 
\frac{b_n^2}{\log^2n}\sum_{i=n}^{\infty}\frac{\log^2i}{b_i^2}=O(n) 
\end{equation}
and
\begin{equation}
\label{e12} 
b_n\sum_{i=1}^n \frac{1}{b_i}=O(n\log n).
\end{equation}
Assume that
\begin{equation}
\label{e13} 
\sum_{n=1}^{\infty}{\mathbb P}\left(|X|>\frac{b_n}{\log n}\right) < \infty,
\end{equation}
then
\begin{equation} 
\label{e14} 
\frac{1}{b_n}\sum_{k=1}^n (X_k-{\mathbb E}X_k) \stackrel{a.s.}{\longrightarrow} 0.
\end{equation}  
\end{theorem} 

Obviously the condition $b_n/\log n \uparrow \infty$ includes the case $b_n=n^{1/r}$ for some $1<r<2$ and then Theorem \ref{t12} includes the classic Marcinkiewicz-Zygmund strong law of large numbers.\vspace*{0.2cm}

\noindent{\bf Definition 1.2.} A sequence of random variables $\{X_n, n \ge 1\}$ is said to be \emph{stochastically dominated} by a random variable $X$ if there exists a constant $C > 0$ such that
\begin{equation*}{\mathbb P}(|X_n| > x) \leq C\,{\mathbb P}(|X| > x) \mbox{ for all } x\geq 0 \mbox{ and } n \ge 1.\end{equation*} 

A sequence of random variables $\{Y_n, n\ge 1\}$ is said to converge completely to a constant
$a$ if for any $\varepsilon>0$,
$$\sum_{n=1}^{\infty}{\mathbb P}(|Y_n-a|>\varepsilon)<\infty.$$

This concept was introduced firstly by Hsu and Robbins (1947). By the Borel-Cantelli lemma, complete convergence implies almost sure convergence and is strictly stronger than it. Results of complete convergence type have important applications in some areas such as the theory of precise asymptotics, the consistency of estimators in regression models. For the classical complete convergence results, see Erdős (1949) and Baum and Katz (1965). 

The following still stronger notion, complete moment convergence, was introduced by Chow (1988). Let $\{Y_n, n\ge 1\}$ be a sequence of random variables and $a_n>0$, $b_n>0$, $q>0$. If
$$\sum_{n=1}^{\infty}a_n{\mathbb E}\{b_n^{-1}|Y_n|-\varepsilon\}_{+}^q<\infty
\;\;\mbox{for some or all}\;\varepsilon>0,$$
then the above result was called complete moment convergence. By the statement in Remark 2.3, complete moment convergence implies complete convergence. Results of this type are served as key tools for precise asymptotics and for the convergence rates of randomly weighted sums and of nonparametric estimators. Under dependence such as pairwise NQD, these properties are no longer automatic. The main purpose of the present paper is establishing some new results of the complete convergence and complete moment convergence for pairwise NQD random variables.

Huang et al. (2011) obtained the following complete convergence theorem for pairwise NQD random variables.
\begin{theorem}\label{t13} Let $\{X_n, n \ge 1\}$ be a sequence of non-identically distributed pairwise NQD random variables stochastically dominated by $X$ such that ${\mathbb E}|X|^p<\infty, 0<p<2$. If $1\leq p<2$, assume that ${\mathbb E}X_n=0, n \geq 1$. Then
\begin{equation} 
\label{e15} 
\sum_{n=1}^{\infty} \frac{1}{n} {\mathbb P}\left(\max_{1\leq j\leq n} \left|\sum_{k=1}^j X_k\right| > n^{1/p} \log n \varepsilon \right) < \infty, \mbox{ for all } \varepsilon > 0. 
\end{equation}   
\end{theorem} 

Wu and Hu (2025) presented the following strong limit theorem for pairwise NQD random variables.
\begin{theorem}\label{t14} 
Let $\{X_n, n \ge 1\}$ be a sequence of pairwise NQD random variables and be stochastically dominated by a
random variable $X$. Assume that
\begin{equation} 
\label{e16}  
\frac{1}{n^{1/p}}{\mathbb E}|X|I(|X| > n^{\mu}) = o\left(\frac{1}{n}\right), 1<p<2, 
\end{equation}   
where $0<\mu<1/p-1/2$, then ${\mathbb E}|X|^p<\infty$ implies
\begin{equation} 
\label{e17}
\sum_{n=1}^{\infty}\frac{1}{n}{\mathbb P}\left(\max_{1\leq j\leq n}\left|\sum_{k=1}^j (X_k-{\mathbb E}X_k)\right| > n^{1/p} \varepsilon \right)<\infty, \mbox{ for all } \varepsilon > 0. 
\end{equation}  
\end{theorem} 

In this work, the authors study the complete convergence and complete moment convergence for pairwise NQD random variables with general moment conditions, and present some new and stronger results that extend and improve Theorems \ref{t12}, \ref{t13} and \ref{t14} under the same or similar conditions. The contributions of this article are threefold. First, Theorem \ref{t21} generalizes Theorem \ref{t13} since Theorem \ref{t13} is a special case of Theorem \ref{t21} with $b_n=n^{1/p}\log n$. Second, Corollary \ref{c23} improves Theorem \ref{t14} for the case $1<p<2$ by obtaining a stronger conclusion under the same conditions. In the boundary case $p=1$, Corollary \ref{c23} also improves Theorem \ref{t13} in the same sense. Third, under similar conditions, the authors establish the complete convergence result in Theorem \ref{t21}, which is strictly stronger than the almost sure convergence conclusion of Theorem \ref{t12}. In the next section, several remarks and examples are provided to illustrate in detail the value and significance of the main results of this paper in comparison with Theorems \ref{t12}, \ref{t13} and \ref{t14}.

Throughout this paper, the symbol $C$ denotes a positive constant which may differ from one place to another. $\log x=\max\{1,\ln x\}$, The symbol $I(A)$ denotes the indicator function of the event $A$.

\section{Main results}
\label{s2}
We state our main results and their proofs will be presented in next section.

\begin{theorem}\label{t21}
Let $\{X_n, n \ge 1\}$ be a sequence of pairwise NQD random variables stochastically dominated by a
random variable $X$ and $\{b_n, n \ge 1\}$ be a sequence of constants satisfying $b_0=0$, $0<b_n/\log n\uparrow\infty$ and
\begin{equation} 
\label{e21} 
\frac{b_n^2}{\log^2n}\sum_{i=n}^{\infty}\frac{\log^2i}{b_i^2}=O(n).
\end{equation} 
Assume that
\begin{equation} 
\label{e22} 
{\mathbb E}|X|I\left(|X| > \frac{b_n}{\log n}\right)=o\left(\frac{b_n}{n}\right)
\end{equation} 
and
\begin{equation} 
\label{e23} 
\sum_{n=1}^{\infty}{\mathbb P}\left(|X| > \frac{b_n}{\log n}\right)<\infty,
\end{equation} 
then
\begin{equation}
\label{e24} 
\sum_{n=1}^{\infty}\frac{1}{n}{\mathbb P}\left(\max_{1\leq j\leq n}\left|\sum_{k=1}^j(X_k-{\mathbb E}X_k)\right| > b_n\varepsilon\right)<\infty, \mbox{ for all } \varepsilon > 0.
\end{equation} 
\end{theorem} 

If an additional condition $b_{2n}/b_n=O(1)$ is imposed on the sequence $\{b_n, n \ge 1\}$ in Theorem \ref{t21}, then we obtain the following result.

\begin{corollary}
\label{c21} 
Let $\{X_n, n \ge 1\}$ be a sequence of pairwise NQD random variables stochastically dominated by a
random variable $X$ and $\{b_n, n \ge 1\}$ be a sequence of constants satisfying $b_0=0$, $0<b_n/\log n\uparrow\infty$ and $b_{2n}/b_n=O(1)$. Then assumptions \eqref{e21}, \eqref{e22}, and \eqref{e23} imply \eqref{e24}. Moreover,
\[ \frac{1}{b_n}\sum_{k=1}^n (X_k-{\mathbb E}X_k)\stackrel{a.s.}{\longrightarrow} 0. \] 
\end{corollary} 

\noindent{\bf Remark 2.1.} Under the hypotheses of Corollary \ref{c21} we obtain the result of complete convergence
\eqref{e24}. Compared with Theorem \ref{t12}, we add condition \eqref{e22} and replace $b_{n+1}/b_n=O(1)$ by $b_{2n}/b_n=O(1)$, but we remove condition \eqref{e12}. The conclusion \eqref{e24} is much stronger than \eqref{e14} which will be shown in the proof of Corollary \ref{c21}. Thus, to some extent, Corollary \ref{c21} partially improves Theorem \ref{t12} through the strength of its conclusion.\vspace*{0.1cm}

It seems quite difficult to solve the following problem, namely, to establish the complete convergence theorem for pairwise NQD sequences under exactly the same conditions as those in Theorem 1.2. Despite our efforts to solve this problem, it is still an open problem.\vspace*{0.2cm}

\noindent{\bf Remark 2.2.} We will illustrate Theorem \ref{t13} for $1\leq p<2$ is a special case of Theorem \ref{t21} with $b_n=n^{1/p}\log n$ and hence Theorem \ref{t21} generalizes Theorem \ref{t13}. We need only to verify \eqref{e21}, \eqref{e22} and \eqref{e23} under the condition ${\mathbb E}|X|^p<\infty$.

Firstly, since ${\mathbb E}|X|^p<\infty$ is equivalent to $\sum_{n=1}^{\infty}{\mathbb P}\left(|X| > n^{1/p}\right)<\infty$, \eqref{e23} is verified.

Secondly, we can obtain \eqref{e21} from 
\[ \frac{b_n^2}{\log^2n} \sum_{i=n}^{\infty} \frac{\log^2i}{b_i^2} = n^{2/p} \sum_{i=n}^{\infty} \frac{1}{i^{2/p}} = O(n).\] 

Finally, we have \eqref{e22} by ${\mathbb E}|X|^p<\infty$ and
\begin{align*}
\frac{n}{b_n} {\mathbb E}|X| I\left(|X| > \frac{b_n}{\log n}\right)& = \frac{n^{1-1/p}}{\log n} {\mathbb E}|X|I\left(|X| > n^{1/p}\right)\\
 & \leq \frac{1}{\log n} {\mathbb E}|X|^pI\left(|X| > n^{1/p}\right) = o(1).
\end{align*}

\noindent{\bf Example 2.1.} It is worthy to point out that there exist random variable $X$ and $\{b_n, n \ge 1\}$ satisfy the conditions \eqref{e21}, \eqref{e22} and \eqref{e23}. For example, let $b_n=n^{1/p}$ for some $1<p<2$ and assume that the random variable $X$ follows exponential distribution with parameter $\lambda>0$, that is, the distribution density function of $X$ is
\[ f(x)=\left\{ \begin{array}{rl} \lambda {\mathrm e}^{-\lambda x}, & x > 0\\
 0, & x \leq 0. \end{array} \right. \]
Then by $1<p<2$ and some standard computations, we have
\[ \frac{b_n^2}{\log^2n}\sum_{i=n}^{\infty}\frac{\log^2i}{b_i^2}=\frac{n^{2/p}}{\log^2n}\sum_{i=n}^{\infty}\frac{\log^2i}{i^{2/p}}=O(n),\] 
\begin{align*}
\frac{n}{b_n}{\mathbb E}|X|I\left(|X| > \frac{b_n}{\log n}\right)&= n^{1-1/p}{\mathbb E}|X|I\left(|X| > \frac{n^{1/p}}{\log n}\right)\\
 &= n^{1-1/p} \int_{\frac{n^{1/p}}{\log n}}^{\infty}xf(x){\mathrm d}x\\
 &= \frac{n}{{\mathrm e}^{\lambda n^{1/p}/\log n}\log n}+\frac{n^{1-1/p}}{\lambda{\mathrm e}^{\lambda n^{1/p}/\log n}} = o(1)
\end{align*}
and
\begin{align*}
\sum_{n=1}^{\infty}{\mathbb P}\left(|X| > \frac{b_n}{\log n}\right)& = \sum_{n=1}^{\infty} {\mathbb P}\left(|X| > \frac{n^{1/p}}{\log n}\right)\\
 & = \sum_{n=1}^{\infty} \int_{\frac{n^{1/p}}{\log n}}^{\infty} f(x){\mathrm d}x = \sum_{n=1}^{\infty}{\mathrm e}^{- \frac{\lambda n^{1/p}} {\log n}}<\infty.
\end{align*}
 
The above statements indicate that an exponential random variable $X$ satisfies \eqref{e21}, \eqref{e22} and \eqref{e23} for $b_n=n^{1/p}$.\vspace*{0.2cm}

The following example shows that there exist random variable $X$ and $\{b_n, n \ge 1\}$ which are covered by Theorem \ref{t21} but not some results quoted in the Introduction.\vspace*{0.1cm}

\noindent{\bf Example 2.2.} Let $1<p<2$ and $\beta>p+1$. $X$ is a nonnegative random variable satisfies
$${\mathbb P}(X>x)=c\,x^{-p}(\log x)^{-\beta},\ x\ge e,\quad {\mathbb P}(X>x)=1,\ 0\le x<e,$$
where $c=e^{p}$, and let $\{X_{n},n\ge1\}$ be a sequence of pairwise NQD random variables stochastically dominated by the random variable $X$. Note that ${\mathbb E}|X|^{p}<\infty$ while ${\mathbb E}|X|^{q}=\infty$ for
every $q>p$. By the tail integral formula and integration by parts, there exist constants $0<C_{1}\le C_{2}<\infty$ such that, for all $t\ge e$,
\begin{equation}
\label{e25} 
C_{1}t^{1-p}(\log t)^{-\beta}\le {\mathbb E}\big[XI(X>t)\big]\le C_{2}t^{1-p}(\log t)^{-\beta}. 
\end{equation}

Take $b_{n}=n^{1/p}$ and then we have \eqref{e21} by similar arguments as in Example 2.1. By \eqref{e25} with $t_{n}=b_{n}/\log n=n^{1/p}/\log n$ and $\log t_{n}\sim p^{-1}\log n$, we have
$${\mathbb E}\big[XI(X>t_{n})\big]\asymp C\,n^{1/p-1}(\log n)^{p-1-\beta}=o\big(n^{1/p-1}\big)=o(b_{n}/n)$$
and
$${\mathbb P}(X>t_{n})\asymp c\,p^{\beta}n^{-1}(\log n)^{p-\beta}.$$
The former is \eqref{e22} and the latter implies $\sum_{n=1}^{\infty}{\mathbb P}(X>t_{n})<\infty$ since $\beta>p+1$, which is \eqref{e23}. Hence Theorem \ref{t21}
yields \eqref{e17}.

Next, We check that \eqref{e17} cannot be derived from some results quoted in the Introduction. Theorem \ref{t14} requires the existence of $\mu\in(0,1/p-1/2)$ such that
${\mathbb E}|X|I(|X|>n^{\mu})=o(n^{1/p-1})$. However, by \eqref{e25}, $p>1$ and $\mu<1/p-1/2$,
$$\frac{{\mathbb E}[XI(X>n^{\mu})]}{n^{1/p-1}}\asymp C\,n^{(p-1)(1/p-\mu)}(\log n)^{-\beta}\to\infty.$$
Hence the moment condition \eqref{e16} of Theorem \ref{t14} fails for every admissible $\mu$. Theorem 1.1 does not apply either, since $b_{n}/n=n^{1/p-1}\to0$ violates $b_{n}/n\uparrow\infty$. Theorem \ref{t13} only produces the complete convergence \eqref{e15} under the assumption ${\mathbb E}|X|^{p}<\infty$, which is weaker than \eqref{e17}. In Theorem \ref{t13}, it is not feasible to increase the value of $p$ so as to improve the threshold $n^{1/p}\log n$ to $n^{1/p}$, since ${\mathbb E}|X|^{q}=\infty$ for all $q>p$. Finally, Theorem \ref{t12} is applicable in this example but yields
only the almost sure convergence \eqref{e14}, which is strictly weaker than \eqref{e17}.\vspace*{0.1cm}

\noindent{\bf Example 2.3.} Let $X$ be a nonnegative random variable as described in Example 2.2, let $Z_1,Z_2,\ldots$ be independent copies of $X$, and let $a_n=n/(n+1)$. Put $X_n=a_nZ_n, n\ge1.$ Then $\{X_n, n\ge1\}$ is pairwise independent, hence pairwise NQD. It is not identically distributed, since $X_n\overset{d}{=}a_nX$ and $a_n\uparrow1$ strictly. It is stochastically dominated by $X$ with $C=1$, because $0<a_n<1$ and $Z_n\stackrel{d}{=}X$ give 
\[
{\mathbb P}(|X_n|>x)={\mathbb P}(|Z_n|>x/a_n)={\mathbb P}(|X|>x/a_n)\le {\mathbb P}(|X|>x)
\]
for every $x\ge0$ and every $n\ge1$.\vspace*{0.1cm}

Taking $b_n=n^{1/p}$, conditions (2.1)--(2.3) hold by the computations in Example 2.2 (they depend only on the tail of the dominator), so Theorem 2.1 yields (2.4) at the exact
Marcinkiewicz--Zygmund scale. Neither Theorem 1.2 (identical distributions required) nor Theorem 1.4 (its moment condition fails for every admissible $\mu$) applies, and Theorem 1.3 gives only the larger threshold $n^{1/p}\log n$.\vspace*{0.1cm}

Since domination is used in our proofs only through the transfer inequalities of Lemma 3.3, it restricts the tails of the marginals and imposes no restriction on the dependence structure.\vspace*{0.1cm}

Now we present some results on the complete moment convergence for pairwise NQD random variables.

\begin{theorem}
\label{t22} 
Let $\{X_n, n \ge 1\}$ be a sequence of pairwise NQD random variables stochastically dominated by a
random variable $X$ and $\{b_n, n \ge 1\}$ be a sequence of constants satisfying \eqref{e21},
\begin{equation} 
\label{e26} 
b_0=0, 0<\frac{b_n}{\log n}\uparrow\infty, \frac{b_{n+1}}{b_n}=O(1)
\end{equation} 
and 
\begin{equation} 
\label{e27} 
\frac{b_n^{\theta}}{\log^{\theta}n}\sum_{i=1}^n \frac{\log^{\theta}i}{b_i^{\theta}}=O(n),\; 0<\theta<2.
\end{equation} 
Assume that \eqref{e23} holds and
\begin{equation} 
\label{e28} 
{\mathbb E}|X|I\left(|X| > \frac{b_n}{\log n}\right)=o\left(\frac{b_n}{n\log n}\right),
\end{equation} 
then
\begin{equation}
\label{e29}
\sum_{n=1}^{\infty}\frac{1}{n}{\mathbb E}\left\{\frac{\log n}{b_n}\left|\sum_{k=1}^n(X_k-{\mathbb E}X_k)\right|-\varepsilon\log n\right\}_+^{\theta}<\infty, \mbox{ for all } \varepsilon > 0.
\end{equation} 
\end{theorem} 

Take $b_n=n^{1/p}\log n$ ($1\leq p<2$) in Theorem \ref{t22}, we can obtain the following corollary.
\begin{corollary} 
\label{c22}
Let $\{X_n, n \ge 1\}$ be a sequence of pairwise NQD random variables stochastically dominated by a
random variable $X$ with ${\mathbb E}|X|^p<\infty$ ($1\leq p<2$), then for $0<\theta<p$,
\begin{equation}
\label{e210}
\sum_{n=1}^{\infty}\frac{1}{n^{1+\theta/p}}{\mathbb E}\left\{\left|\sum_{k=1}^n(X_k-{\mathbb E}X_k)\right|-\varepsilon n^{1/p}\log n\right\}_+^{\theta}<\infty, \mbox{ for all } \varepsilon > 0.
\end{equation}  
\end{corollary} 

\begin{theorem}
\label{t23} 
Let $\{X_n, n \ge 1\}$ be a sequence of pairwise NQD random variables stochastically dominated by a
random variable $X$ and $\{b_n, n \ge 1\}$ be a sequence of constants satisfying
\begin{equation} 
\label{e211}
 b_0=0, 0<\frac{b_n}{n^{\eta}}\uparrow\infty, \frac{b_{n+1}}{b_n}=O(1), \mbox{and}\;\;b_n^{\theta}\sum_{i=1}^n \frac{1}{b_i^{\theta}}=O(n),
\end{equation}
where $\eta > 1/2$, $ 0<\theta<2$. Assume that
\begin{equation}
\label{e212}  
{\mathbb E}|X|I\left(|X| > \frac{b_n}{n^{\eta}}\right)=o\left(\frac{b_n}{n}\right)
\end{equation} 
and 
\begin{equation}
\label{e213}  
\sum_{n=1}^{\infty}{\mathbb P}(|X| > b_n)<\infty,
\end{equation} 
then 
\begin{equation}
\label{e214}
\sum_{n=1}^{\infty}\frac{1}{n}{\mathbb E}\left\{\frac{1}{b_n}\max_{1 \leq j \leq n}\left|\sum_{k=1}^j(X_k-{\mathbb E}X_k)\right|-\varepsilon\right\}_+^{\theta}<\infty, \mbox{ for all } \varepsilon > 0.
\end{equation}  
\end{theorem} 

Take $b_n=n^{1/p}$ ($1\leq p<2$) and $0<\theta<p<1/\eta$ in Theorem \ref{t23}, we can obtain the following corollary.
\begin{corollary} 
\label{c23}
Let $\{X_n, n \ge 1\}$ be a sequence of pairwise NQD random variables stochastically dominated by a
random variable $X$ with ${\mathbb E}|X|^p<\infty$ ($1\leq p<2$). Assume that
\begin{equation}
\label{e215}
{\mathbb E}|X|I(|X| > n^{1/p-\eta})=o(n^{1/p-1}), 1/2<\eta<1/p,
 \end{equation}
then for $0<\theta<p$,
\begin{equation}
\label{e216} 
\sum_{n=1}^{\infty}\frac{1}{n^{1+\theta/p}}{\mathbb E}\left\{\max_{1\leq j\leq n}\left|\sum_{k=1}^j(X_k-{\mathbb E}X_k)\right|-\varepsilon n^{1/p}\right\}_+^{\theta}<\infty, \mbox{ for all } \varepsilon > 0.
\end{equation}
\end{corollary} 

\noindent{\bf Remark 2.3.} Since, for $1<p<2$, the conditions of Corollary \ref{c23} are the same as those of Theorem
1.4, and
\begin{align*}
 \infty &> \sum_{n=1}^{\infty} \frac{1}{n^{1+\theta/p}}{\mathbb E}\left\{\max_{1\leq j\leq n}\left|\sum_{k=1}^j(X_k-{\mathbb E}X_k)\right|-\varepsilon n^{1/p}\right\}_+^{\theta}\\
& = \sum_{n=1}^{\infty}\frac{1}{n}\int_0^{\infty}{\mathbb P}\left(n^{-1/p}\max_{1\leq j\leq n}\left|\sum_{k=1}^j(X_k-{\mathbb E}X_k)\right|-\varepsilon > t^{1/\theta}\right){\mathrm d}t\\
& \geq \sum_{n=1}^{\infty} \frac{1}{n}\int_0^{\varepsilon^{\theta}} {\mathbb P}\left(n^{-1/p}\max_{1\leq j\leq n}\left|\sum_{k=1}^j (X_k-{\mathbb E}X_k)\right| > \varepsilon +t^{1/\theta}\right){\mathrm d}t\\
&\geq \varepsilon^{\theta} \sum_{n=1}^{\infty} \frac{1}{n}{\mathbb P}\left(\max_{1\leq j\leq n}\left|\sum_{k=1}^j (X_k-{\mathbb E}X_k)\right| > 2n^{1/p}\varepsilon \right),
\end{align*}
that is, \eqref{e216} is stronger than \eqref{e17}, Theorem \ref{t23} and Corollary \ref{c23} improve Theorem \ref{t14}.\vspace*{0.2cm} 

Next we show that the case $p=1$ in Corollary \ref{c23}
is of independent interest: it lies outside the range $1<p<2$ adopted by Theorem \ref{t14} and is also not covered by Theorem \ref{t13}. Note that for $p=1$ the additional condition ${\mathbb E}|X|I(|X|>n^{1-\eta})=o(1)$ is
automatically satisfied under the assumption ${\mathbb E}|X|<\infty$, so that Corollary \ref{c23} with $p=1$ asserts
that ${\mathbb E}|X|<\infty$ alone implies 
\begin{equation}
\label{e217}
\sum_{n=1}^{\infty}\frac{1}{n^{1+\theta}}
{\mathbb E}\left\{\max_{1\le j\le n}\left|\sum_{k=1}^{j}(X_{k}-{\mathbb E}X_{k})\right|-\varepsilon n\right\}_{+}^{\theta}
<\infty
\end{equation}
for every $0<\theta<1$ and all $\varepsilon>0$. This case is not covered by
Theorem \ref{t14}, which covers the range $1<p<2$. Even if one formally extends the moment condition of Theorem \ref{t14} to the case $p=1$ (with
$0<\mu<1/2$; condition \eqref{e16} becomes ${\mathbb E}|X|I(|X|>n^{\mu})=o(1)$, which is automatically satisfied under the assumption ${\mathbb E}|X|<\infty$), its conclusion \eqref{e17} for $p=1$ is only a complete convergence statement, whereas \eqref{e217} yields complete moment convergence. The latter is strictly stronger, as shown above. For $p=1$, Theorem \ref{t13} requires ${\mathbb E}|X|<\infty$ and yields
$$\sum_{n=1}^{\infty}\frac{1}{n}{\mathbb P}\left(\max_{1\le j\le n}\left|\sum_{k=1}^{j}X_{k}\right|>n\log n\,\varepsilon\right)<\infty,$$
which is weaker than \eqref{e17} for $p=1$ and hence is also weaker than \eqref{e217}.

Finally, it is important to point out that the strict condition $\theta<p$ cannot be relaxed to $\theta\le p$. When
$\theta=p=1$ the terms $L_3$, $L_6$, and $L_7$ in the proof of Theorem \ref{t23} in Section 3 take the form
\[
\sum_{n=1}^{\infty}\frac{1}{n}{\mathbb E}|X|I(|X|>n)\asymp {\mathbb E}|X|\log(1+|X|),
\]
the finiteness of which is the classical moment condition used in Chow (1988).

\section{Lemmata and proofs}
\label{s3} 

To prove our main results, we first present three technical lemmas. The first lemma is proved in (Lehmann, 1966). 
\begin{lemma} 
\label{l31} 
Let $\{X_n, n \ge 1\}$ be a sequence of pairwise NQD random variables and $\{f_n, n \ge 1\}$ be a sequence of non-decreasing functions. Then $\{f_n(X_n), n \ge 1\}$ is still a sequence of pairwise NQD random variables.
\end{lemma} 

The second lemma can be found in (Wu, 2002). 
\begin{lemma}
\label{l32} 
Let $\{X_n, n \ge 1\}$ be a pairwise NQD mean zero sequence of random variables and ${\mathbb E}X_n^2<\infty$. Let $T_j(k)=\sum_{i=j+1}^{j+k}X_i, j\geq 0$. Then
\[ {\mathbb E}(T_j(k))^2 \leq C\sum_{i=j+1}^{j+k}{\mathbb E}X_i^2, {\mathbb E}\max_{1\leq k\leq n}(T_j(k))^2\leq C\log^2n \sum_{i=j+1}^{j+n} {\mathbb E}X_i^2.\] 
\end{lemma} 

The final lemma can be easily proved by using integration by parts and hence we omit the details.
\begin{lemma}
\label{l33} 
Let $\{X_{n}, n\geq1\}$ be a sequence of random variables which are stochastically dominated by a random variable $X$. Then there exists a constant $C$ such that, for all $q>0$ and $x>0$,

\noindent(i)$\;\;$${\mathbb E}|X_{k}|^qI(|X_{k}|\leq x)\leq C\{{\mathbb E}|X|^qI(|X|\leq x)+x^q{\mathbb P}(|X|>x)\}$,

\noindent(ii)$\;\;$${\mathbb E}|X_{k}|^qI(|X_{k}|>x)\leq C{\mathbb E}|X|^qI(|X|> x)$.
\end{lemma}\vspace*{0.2cm}

\noindent{\bf Proof of Theorem \ref{t21}.} For fixed $n \ge 1$, denote for $1\leq k\leq n$ 
\begin{align*}
X_k^{\prime} = & -\frac{b_n}{\log n}I\left(X_k<-\frac{b_n}{\log n}\right)+X_k I\left(|X_k|\leq \frac{b_n}{\log n}\right)+\frac{b_n}{\log n}I\left(X_k > \frac{b_n}{\log n}\right), \\
X_k^{\prime\prime} = & X_k-X_k^{\prime}=\left(X_k+\frac{b_n}{\log n}\right)I\left(X_k<-\frac{b_n}{\log n}\right)+\left(X_k-\frac{b_n}{\log n}\right)I\left(X_k > \frac{b_n}{\log n}\right). 
\end{align*}
Then
\begin{align*}
& \sum_{n=1}^{\infty} \frac{1}{n}{\mathbb P}\left(\max_{1\leq j\leq n}\left|\sum_{k=1}^j(X_k-{\mathbb E}X_k)\right| > b_n\varepsilon\right)\\
& \leq \sum_{n=1}^{\infty} \frac{1}{n}{\mathbb P}\left(\bigcup_{k=1}^n\left\{|X_k| > \frac{b_n}{\log n}\right\}\right) + \sum_{n=1}^{\infty} \frac{1}{n} {\mathbb P}\left(\max_{1\leq j\leq n} \left|\sum_{k=1}^j(X_k^{\prime}-{\mathbb E}X_k)\right| > b_n\varepsilon\right) \\
& \leq \sum_{n=1}^{\infty}\frac{1}{n}\sum_{k=1}^{n}{\mathbb P}\left(|X_k| > \frac{b_n}{\log n}\right) + \sum_{n=1}^{\infty}\frac{1}{n}{\mathbb P}\left(\max_{1\leq j\leq n}\left|\sum_{k=1}^j(X_k^{\prime}-{\mathbb E} X_k^{\prime}) \right| + \max_{1\leq j\leq n} \left|\sum_{k=1}^j {\mathbb E}X_k^{\prime\prime}\right| > b_n\varepsilon\right)\\
& \hateq I_1+I_2.
\end{align*} 
By Definition 1.2 and \eqref{e23} we can obtain $I_1<\infty$. By Lemma \ref{l33} and \eqref{e22},
\begin{align*}
\frac{1}{b_n} \max_{1\leq j\leq n} \left|\sum_{k=1}^j{\mathbb E}X_k^{\prime\prime}\right|& \leq \frac{1}{b_n} \sum_{k=1}^n {\mathbb E}|X_k|I\left(|X_k| > \frac{b_n}{\log n}\right) \\
&\leq \frac{Cn}{b_n}{\mathbb E}|X|I\left(|X| > \frac{b_n}{\log n}\right)\rightarrow 0 \mbox{ as } n\rightarrow\infty. 
\end{align*}
For sufficiently large $n$, by Markov's inequality, Lemma \ref{l32} and Lemma \ref{l33},
\begin{align*}
I_2&\leq \sum_{n=1}^{\infty} \frac{1}{n}{\mathbb P}\left(\max_{1\leq j\leq n} \left|\sum_{k=1}^j (X_k^{\prime}-{\mathbb E}X_k^{\prime})\right| > b_n\varepsilon/2\right)\\
&\leq C\sum_{n=1}^{\infty} \frac{1}{nb_n^2}{\mathbb E}\left(\max_{1\leq j\leq n}\left|\sum_{k=1}^j (X_k^{\prime} - {\mathbb E}X_k^{\prime})\right|\right)^2\\
&\leq C\sum_{n=1}^{\infty}\frac{\log^2n}{nb_n^2}\sum_{k=1}^n{\mathbb E}X_k^2I\left(|X_k|\leq \frac{b_n}{\log n}\right) + C\sum_{n=1}^{\infty}\frac{1}{n}\sum_{k=1}^n {\mathbb P}\left(|X_k| > \frac{b_n}{\log n}\right) \\
&\leq C\sum_{n=1}^{\infty}\frac{\log^2n}{b_n^2}{\mathbb E}X^2I\left(|X|\leq \frac{b_n}{\log n}\right) + C\sum_{n=1}^{\infty}{\mathbb P}\left(|X| > \frac{b_n}{\log n}\right) \\
& \hateq I_3 + I_4.
\end{align*}
By \eqref{e23} we can obtain directly $I_4<\infty$. It follows by \eqref{e21} and \eqref{e23} that
\begin{align*}
I_3
 & = C\sum_{i=1}^{\infty} {\mathbb E}X^2 I\left(\frac{b_{i-1}}{\log(i-1)}<|X|\leq \frac{b_i}{\log i}\right) \sum_{n=i}^{\infty} \frac{\log^2n}{b_n^2} \\
 & \leq C\sum_{i=1}^{\infty}\frac{i\log^2i}{b_i^2}{\mathbb E}X^2I\left(\frac{b_{i-1}}{\log(i-1)}<|X|\leq \frac{b_i}{\log i}\right) \\
 & \leq C\sum_{i=1}^{\infty} i{\mathbb P} \left(\frac{b_{i-1}}{\log(i-1)}<|X|\leq \frac{b_i}{\log i}\right) \\
 & \leq C\sum_{n=1}^{\infty} {\mathbb P}\left(|X| > \frac{b_n}{\log n}\right)<\infty. \hspace{2cm} \Box
\end{align*}

\noindent{\bf Proof of Corollary \ref{c21}.} 
From \eqref{e24}, we obtain for arbitrary $\varepsilon > 0$,
\begin{align*}
\infty & > \sum_{n=1}^{\infty} \frac{1}{n}{\mathbb P}\left(\max_{1\leq j\leq n}\left|\sum_{k=1}^j(X_k-{\mathbb E}X_k)\right| > b_n\varepsilon\right)\\
 & = \sum_{i=0}^{\infty} \sum_{n=2^i}^{2^{i+1}-1}\frac{1}{n}{\mathbb P}\left(\max_{1\leq j\leq n}\left|\sum_{k=1}^j(X_k-{\mathbb E}X_k)\right| > b_n\varepsilon\right)\\
 &\geq \frac{1}{2}\sum_{i=1}^{\infty} {\mathbb P}\left(\max_{1\leq j\leq 2^i} \left|\sum_{k=1}^j(X_k-{\mathbb E}X_k)\right| > b_{2^{i+1}} \varepsilon\right).
\end{align*}
Hence by the arbitrariness of $\varepsilon > 0$, the Borel-Cantelli Lemma and the condition $b_{2n}/b_n=O(1)$, we have
\[ \frac{1}{b_{2^{i}}}\max_{1\leq j\leq 2^i}\left|\sum_{k=1}^j(X_k-{\mathbb E}X_k)\right|\stackrel{a.s.}{\longrightarrow} 0.\] 
For all given positive integers $n$, there exists a positive integer $i_0$ such that $2^{i_0-1}\leq n<2^{i_0}$. Hence we can obtain $i_0\rightarrow\infty$ as $n\rightarrow\infty$, and
\begin{align*}
\frac{1}{b_n}\left|\sum_{k=1}^n (X_k-{\mathbb E}X_k)\right|& \leq \max_{2^{i_0-1}\leq j<2^{i_0}}\frac{1}{b_j}\left|\sum_{k=1}^{j}(X_k-{\mathbb E}X_k)\right| \\
 & \leq \frac{1}{b_{2^{i_0-1}}}\max_{1\leq j<2^{i_0}}\left|\sum_{k=1}^{j}(X_k-{\mathbb E}X_k)\right| \\
 & \leq \frac{C}{b_{2^{i_0}}}\max_{1\leq j<2^{i_0}}\left|\sum_{k=1}^{j}(X_k-{\mathbb E}X_k)\right| \stackrel{a.s.}{\longrightarrow} 0. \hspace{2cm} \Box
\end{align*}

\noindent{\bf Proof of Theorem \ref{t22}.} We have 
\begin{align*}
& \sum_{n=1}^{\infty} \frac{1}{n}{\mathbb E}\left\{\frac{\log n}{b_n}\left|\sum_{k=1}^n(X_k-{\mathbb E}X_k)\right|-\varepsilon\log n\right\}_+^{\theta} \\
& = \sum_{n=1}^{\infty} \frac{\log^{\theta}n}{nb_n^{\theta}}\int_0^{\infty}{\mathbb P}\left(\left|\sum_{k=1}^n(X_k-{\mathbb E}X_k)\right| > b_n\varepsilon+t^{1/\theta}\right){\mathrm d}t \\
&\leq \sum_{n=1}^{\infty} \frac{1}{n}{\mathbb P}\left(\left|\sum_{k=1}^n(X_k-{\mathbb E}X_k)\right| > b_n\varepsilon\right) + \sum_{n=1}^{\infty} \frac{\log^{\theta}n}{nb_n^{\theta}} \int_{\frac{b_n^{\theta}}{\log^{\theta}n}}^{\infty} {\mathbb P}\left(\left|\sum_{k=1}^n(X_k-{\mathbb E}X_k)\right| > t^{1/\theta}\right){\mathrm d}t \\
&\hateq J_1 + J_2.
\end{align*}

It is easy to check that \eqref{e28} is stronger than \eqref{e22}. Therefore, under the conditions of Theorem \ref{t22}, \eqref{e24} remains true which yields $J_1<\infty$. Hence we only need to prove $J_2<\infty$. For all $t\geq b_n^{\theta}/\log^{\theta}n$, denote 
\begin{align*}
\widehat{X}_k^{\prime} & = -t^{1/{\theta}}I(X_k<-t^{1/{\theta}})+X_kI(|X_k|\leq t^{1/{\theta}})+t^{1/{\theta}}I(X_k > t^{1/{\theta}})\\
\widehat{X}_k^{\prime\prime} & = X_k-\widehat{X}_k^{\prime}=(X_k+t^{1/{\theta}})I(X_k<-t^{1/{\theta}})+(X_k-t^{1/{\theta}})I(X_k > t^{1/{\theta}}).
\end{align*}
Then
\begin{align*}
J_2&\leq \sum_{n=1}^{\infty}\frac{\log^{\theta}n}{nb_n^{\theta}}\int_{\frac{b_n^{\theta}}{\log^{\theta}n}}^{\infty}{\mathbb P}\left(\bigcup_{k=1}^n\{|X_k| > t^{1/{\theta}}\}\right){\mathrm d}t\\
&\quad\;+\sum_{n=1}^{\infty}\frac{\log^{\theta}n}{nb_n^{\theta}}\int_{\frac{b_n^{\theta}}{\log^{\theta}n}}^{\infty}{\mathbb P}\left(\left|\sum_{k=1}^n\left(\widehat{X}_k^{\prime}-{\mathbb E}X_k\right)\right| > t^{1/\theta}\right){\mathrm d}t\\
& \hateq J_3 + J_4.
\end{align*}
Noting that $\int_a^{\infty}{\mathbb P}(|Y| > t^{1/\theta}){\mathrm d}t\leq {\mathbb E}|Y|^{\theta}I(|Y| > a^{1/\theta})$, by Definition 1.2, \eqref{e23}, \eqref{e26} and \eqref{e27}, we have
\begin{align*}
J_3 &\leq \sum_{n=1}^{\infty} \frac{\log^{\theta}n}{b_n^{\theta}}\int_{\frac{b_n^{\theta}}{\log^{\theta}n}}^{\infty}{\mathbb P}\left(|X| > t^{1/{\theta}}\right){\mathrm d}t \\
 &\leq \sum_{n=1}^{\infty} \frac{\log^{\theta}n}{b_n^{\theta}}{\mathbb E}|X|^{\theta}I\left(|X| > \frac{b_n}{\log n}\right) \\
 & = \sum_{n=1}^{\infty} \frac{\log^{\theta}n}{b_n^{\theta}}\sum_{i=n}^{\infty}{\mathbb E}|X|^{\theta}I\left(\frac{b_i}{\log i}<|X|\leq\frac{b_{i+1}}{\log(i+1)}\right) \\
 & = \sum_{i=1}^{\infty} {\mathbb E}|X|^{\theta}I\left(\frac{b_i}{\log i}<|X|\leq\frac{b_{i+1}}{\log(i+1)}\right)\sum_{n=1}^{i}\frac{\log^{\theta}n}{b_n^{\theta}} \\
 & \leq \sum_{i=1}^{\infty} \frac{i\log^{\theta}i}{b_i^{\theta}}{\mathbb E}|X|^{\theta}I\left(\frac{b_i}{\log i}<|X|\leq\frac{b_{i+1}}{\log(i+1)}\right) \\
 & \leq C\sum_{i=1}^{\infty} i\,{\mathbb P}\left(\frac{b_i}{\log i}<|X|\leq\frac{b_{i+1}}{\log(i+1)}\right) \\
 & \leq C\sum_{n=1}^{\infty} {\mathbb P}\left(|X| > \frac{b_n}{\log n}\right)<\infty.
\end{align*}

It follows from Lemma \ref{l33} and \eqref{e28} that
\begin{align*}
\max_{t \geq \frac{b_n^{\theta}}{\log^{\theta}n}} t^{-1/\theta} \left|\sum_{k=1}^n {\mathbb E}\widehat{X}_k^{\prime\prime}\right| & \leq \frac{\log n}{b_n}\sum_{k=1}^n {\mathbb E}|X_k|I\left(|X_k| > \frac{b_n}{\log n}\right)\\
& \leq \frac{n\log n}{b_n}{\mathbb E}|X|I\left(|X| > \frac{b_n}{\log n}\right)\rightarrow 0 \mbox{ as } n\rightarrow\infty.
\end{align*}
Therefore, for sufficiently large $n$,
\[ \left|\sum_{k=1}^n {\mathbb E}\widehat{X}_k^{\prime\prime}\right|< t^{1/\theta}/2 \] 
holds uniformly for $t\geq b_n^{\theta}/\log^{\theta}n$. Hence by Markov's inequality, Lemma \ref{l32} and Lemma \ref{l33}, we obtain 
\begin{align*}
J_4 & \leq \sum_{n=1}^{\infty} \frac{\log^{\theta}n}{nb_n^{\theta}}\int_{\frac{b_n^{\theta}}{\log^{\theta}n}}^{\infty} {\mathbb P}\left(\left|\sum_{k=1}^n\left(\widehat{X}_k^{\prime} - {\mathbb E} \widehat{X}_k^{\prime} \right)\right| > t^{1/\theta}/2\right) {\mathrm d}t \\
 & \leq C\sum_{n=1}^{\infty} \frac{\log^{\theta}n}{nb_n^{\theta}} \int_{\frac{b_n^{\theta}}{\log^{\theta}n}}^{\infty} t^{-2/\theta} {\mathbb E} \left|\sum_{k=1}^n \left(\widehat{X}_k^{\prime} - {\mathbb E}\widehat{X}_k^{\prime} \right) \right|^2{\mathrm d}t \\
 & \leq C\sum_{n=1}^{\infty} \frac{\log^{\theta}n}{b_n^{\theta}} \int_{\frac{b_n^{\theta}}{\log^{\theta}n}}^{\infty} t^{-2/\theta}{\mathbb E}X^2 I\left(|X|\leq \frac{b_n}{\log n}\right) {\mathrm d}t \\
 & \quad\;+ C\sum_{n=1}^{\infty}\frac{\log^{\theta}n}{b_n^{\theta}} \int_{\frac{b_n^{\theta}}{\log^{\theta}n}}^{\infty} t^{-2/\theta}{\mathbb E}X^2I\left(\frac{b_n}{\log n}<|X|\leq t^{1/{\theta}}\right){\mathrm d}t \\
 & \quad\;+ C\sum_{n=1}^{\infty} \frac{\log^{\theta}n}{b_n^{\theta}} \int_{\frac{b_n^{\theta}}{\log^{\theta}n}}^{\infty} {\mathbb P}\left(|X| > t^{1/{\theta}}\right) {\mathrm d}t\\
 &\hateq J_5 + J_6 + J_7.
\end{align*}
By similar arguments as in the proof of $J_3<\infty$, we have that $J_7<\infty$. By $\theta<2$ and similar arguments as in the proof of $I_3<\infty$, we have that 
\begin{align*}
J_5 & \leq C \sum_{n=1}^{\infty} \frac{\log^2n}{b_n^2} {\mathbb E}X^2 I\left(|X|\leq \frac{b_n}{\log n}\right)<\infty.
\end{align*}

Finally, we will show $J_6<\infty$. Let $t=(ub_n/\log n)^{\theta}$, then
\begin{align*}
J_6 & \leq C \sum_{n=1}^{\infty} \frac{\log^2 n}{b_n^2} \int_1^{\infty} u^{\theta-3}{\mathbb E}X^2 I\left(\frac{b_n}{\log n}<|X|\leq \frac{b_n}{\log n}u\right){\mathrm d}u \\
 &= C \sum_{n=1}^{\infty} \frac{\log^2 n}{b_n^2} \sum_{m=1}^{\infty} \int_m^{m+1} u^{\theta-3} {\mathbb E}X^2 I\left(\frac{b_n}{\log n}<|X|\leq \frac{b_n}{\log n}u\right) {\mathrm d}u \\
 & \leq C \sum_{n=1}^{\infty} \frac{\log^2 n}{b_n^2} \sum_{m=1}^{\infty} m^{\theta-3} {\mathbb E}X^2 I\left(\frac{b_n}{\log n}<|X|\leq \frac{b_n}{\log n}(m+1)\right).
\end{align*}
By Fubini’s theorem and $\theta<2$, we have
\begin{align*}
& \sum_{m=1}^{\infty} m^{\theta-3} {\mathbb E}X^2 I\left(\frac{b_n}{\log n}<|X|\leq \frac{b_n}{\log n}(m+1)\right) \\
& = \sum_{m=1}^{\infty} m^{\theta-3} \sum_{i=1}^m {\mathbb E}X^2 I\left(\frac{b_n}{\log n}i<|X|\leq \frac{b_n}{\log n}(i+1)\right) \\
& = \sum_{i=1}^{\infty} {\mathbb E}X^2 I\left(\frac{b_n}{\log n}i<|X|\leq \frac{b_n}{\log n}(i+1)\right) \sum_{m=i}^{\infty} m^{\theta-3} \\
& \leq C \sum_{i=1}^{\infty} i^{\theta-2} {\mathbb E}X^2 I\left(\frac{b_n}{\log n}i<|X|\leq \frac{b_n}{\log n}(i+1)\right) \\
& \leq C \frac{b_n^{2-\theta}}{\log^{2-\theta}n} \sum_{i=1}^{\infty} {\mathbb E}X^{\theta} I\left(\frac{b_n}{\log n}i<|X|\leq \frac{b_n}{\log n}(i+1)\right) \\
& = C \frac{b_n^{2-\theta}}{\log^{2-\theta}n} {\mathbb E}X^{\theta} I\left(|X| > \frac{b_n}{\log n}\right).
\end{align*}
Therefore, by similar arguments as in the proof of $J_3<\infty$, we can obtain
\[ J_6 \leq C\sum_{n=1}^{\infty}\frac{\log^{\theta}n}{b_n^{\theta}}{\mathbb E}X^{\theta}I\left(|X| > \frac{b_n}{\log n}\right)<\infty. \hspace{2cm} \Box \]

\noindent{\bf Proof of Corollary \ref{c22}.} 
Take $b_n=n^{1/p}\log n$ for $n\ge1$, and set $b_0=0$. Then $b_n/\log n=n^{1/p}\uparrow\infty$ and
$b_{n+1}/b_n=O(1)$, so \eqref{e26} holds. Since $1\le p<2$,
\[
\frac{b_n^2}{\log^2 n}\sum_{i=n}^{\infty}\frac{\log^2 i}{b_i^2}
=n^{2/p}\sum_{i=n}^{\infty}\frac{1}{i^{2/p}}\le C n=O(n),
\]
which is \eqref{e21}. For $0<\theta<p$,
\[
\frac{b_n^{\theta}}{\log^{\theta} n}\sum_{i=1}^{n}\frac{\log^{\theta} i}{b_i^{\theta}}
=n^{\theta/p}\sum_{i=1}^{n}i^{-\theta/p}\le\frac{n}{1-\theta/p}=O(n),
\]
which is \eqref{e27}. Moreover, \eqref{e23} reads $\sum_{n=1}^{\infty}{\mathbb P}(|X|>n^{1/p})<\infty$, which is
equivalent to ${\mathbb E}|X|^p<\infty$, and \eqref{e28} reads
${\mathbb E}|X|I(|X|>n^{1/p})=o(n^{1/p-1})$, which follows from
\[
{\mathbb E}|X|I(|X|>n^{1/p})\le n^{1/p-1}{\mathbb E}|X|^p I(|X|>n^{1/p})=o(n^{1/p-1}).
\]
Hence Theorem \ref{t22} applies and we obtain
\[
\sum_{n=1}^{\infty}\frac{1}{n^{1+\theta/p}}
{\mathbb E}\left\{\left|\sum_{k=1}^{n}(X_k-{\mathbb E}X_k)\right|-\varepsilon n^{1/p}\log n\right\}_{+}^{\theta}<\infty,
\quad\text{for all }\varepsilon>0.
\]

In particular, all the above verifications remain valid for the case $p=1$. \eqref{e23} and \eqref{e28} reduce to $\sum_{n=1}^{\infty}{\mathbb P}(|X|>n)<\infty$ and
${\mathbb E}|X|I(|X|>n)=o(1)$, both consequences of ${\mathbb E}|X|<\infty$, and the conclusion holds for
every $0<\theta<1$.

\noindent{\bf Proof of Theorem \ref{t23}.} We have 
\begin{align*}
& \sum_{n=1}^{\infty} \frac{1}{n} {\mathbb E}\left\{\frac{1}{b_n}\max_{1\leq j\leq n}\left|\sum_{k=1}^j(X_k-{\mathbb E}X_k)\right|-\varepsilon\right\}_+^{\theta} \\
& = \sum_{n=1}^{\infty} \frac{1}{nb_n^{\theta}} \int_0^{\infty}{\mathbb P}\left(\max_{1\leq j\leq n} \left|\sum_{k=1}^j(X_k-{\mathbb E}X_k)\right| > b_n\varepsilon+t^{1/\theta}\right) {\mathrm d}t \\
& \leq \sum_{n=1}^{\infty}\frac{1}{n}{\mathbb P} \left(\max_{1\leq j\leq n} \left|\sum_{k=1}^j(X_k-{\mathbb E}X_k)\right| > b_n\varepsilon\right) + \sum_{n=1}^{\infty} \frac{1}{nb_n^{\theta}} \int_{b_n^{\theta}}^{\infty} {\mathbb P}\left(\max_{1\leq j\leq n}\left|\sum_{k=1}^j(X_k-{\mathbb E}X_k)\right| > t^{1/\theta}\right) {\mathrm d}t \\
&\hateq H_1 + H_2.
\end{align*}

We know by Lemma \ref{l31} that $\{X_n^+, n \ge 1\}$ and $\{X_n^-, n \ge 1\}$ are both sequences of pairwise NQD random variables, where $X_n^+=\max\{X_n,0\}$ and $X_n^-=\max\{-X_n,0\}$. Without loss of generality, we assume that $X_n\geq 0$ and $X \geq 0$. We will first show $H_1<\infty$. For fixed $n \ge 1$, denote for $1\leq k\leq n$ that
\[ \widetilde{X}_k^{\prime} = X_k I\left(X_k\leq \frac{b_n}{n^{\eta}}\right) + \frac{b_n}{n^{\eta}} I\left(X_k > \frac{b_n}{n^{\eta}}\right), \widetilde{X}_k^{\prime\prime} = X_k - \widetilde{X}_k^{\prime} = \left(X_k-\frac{b_n}{n^{\eta}}\right)I\left(X_k > \frac{b_n}{n^{\eta}}\right). \] 
Then
\begin{align*}
& H_1 \leq \sum_{n=1}^{\infty} \frac{1}{n} {\mathbb P}\left(\max_{1\leq j\leq n}\left|\sum_{k=1}^j\left(\widetilde{X}_k^{\prime}-{\mathbb E}\widetilde{X}_k^{\prime}\right)\right| > \frac{b_n\varepsilon}{2}\right) + \sum_{n=1}^{\infty} \frac{1}{n} {\mathbb P}\left(\max_{1\leq j\leq n} \left|\sum_{k=1}^j \left(\widetilde{X}_k^{\prime\prime} - {\mathbb E} \widetilde{X}_k^{\prime\prime} \right)\right| > \frac{b_n\varepsilon}{2}\right) \\
&\hateq H_3+H_4.
\end{align*}
By Markov's inequality, Lemma \ref{l32}, and $|\widetilde{X}_k^{\prime}|\leq b_n/n^{\eta}$, we have
\begin{align*}
H_3 &\leq C\sum_{n=1}^{\infty} \frac{1}{nb_n^2} {\mathbb E}\left(\max_{1\leq j\leq n} \left|\sum_{k=1}^j\left(\widetilde{X}_k^{\prime} - {\mathbb E}\widetilde{X}_k^{\prime}\right)\right|\right)^2 \\
 &\leq C\sum_{n=1}^{\infty} \frac{\log^2n}{nb_n^2} \sum_{k=1}^n {\mathbb E}\left(\widetilde{X}_k^{\prime}\right)^2 \leq C\sum_{n=1}^{\infty}\frac{1}{n^{2\eta}}\log^2n <\infty.
\end{align*}

Let 
\[ \widetilde{X}_k^{\prime\prime}=\left(X_k-\frac{b_n}{n^{\eta}}\right) I\left(X_k > \frac{b_n}{n^{\eta}}\right)=Y_k+(X_k-b_n)I(X_k > b_n),\] 
where 
\[ Y_k=\left(X_k-\frac{b_n}{n^{\eta}}\right)I\left(\frac{b_n}{n^{\eta}}<X_k\leq b_n\right)+\left(b_n-\frac{b_n}{n^{\eta}}\right)I(X_k > b_n).\]
We know by Lemma \ref{l31} that $\{Y_k, k\geq 1\}$ is also a sequence of pairwise NQD random variables.
Noting that $|\widetilde{X}_k^{\prime\prime}|\leq X_k I(X_k>b_n/n^{\eta})$ and $|Y_k|\leq X_k I(X_k>b_n/n^{\eta})$. By Lemma \ref{l33} and \eqref{e212}, we have
\begin{equation} 
\label{e31} 
0\leq\frac{1}{b_n}\sum_{k=1}^n {\mathbb E}\widetilde{X}_k^{\prime\prime}\leq \frac{n}{b_n}{\mathbb E}XI\left(X > \frac{b_n}{n^{\eta}}\right)\rightarrow 0\quad\mbox{ as }\quad n\rightarrow\infty 
\end{equation} 
and 
\begin{equation} 
\label{e32} 
0\leq\frac{1}{b_n}\sum_{k=1}^n {\mathbb E}Y_k\leq \frac{n}{b_n}{\mathbb E}XI\left(X > \frac{b_n}{n^{\eta}}\right)\rightarrow 0\quad\mbox{ as }\quad n\rightarrow\infty. 
\end{equation} 
Thus, 
\begin{align*}
&\left\{\max_{1\leq j\leq n} \left|\sum_{k=1}^j (\widetilde{X}_k^{\prime\prime}-{\mathbb E}\widetilde{X}_k^{\prime\prime}) \right| > \frac{b_n\varepsilon}{2} \right\} \\
& \subset \left\{\sum_{k=1}^n \widetilde{X}_k^{\prime\prime} + \sum_{k=1}^n {\mathbb E} \widetilde{X}_k^{\prime\prime} > \frac{b_n\varepsilon}{2}\right\} \\
&\subset \bigcup_{k=1}^n \{X_k > b_n \} \bigcup \left\{\sum_{k=1}^n Y_k + \sum_{k=1}^n {\mathbb E}\widetilde{X}_k^{\prime\prime} > \frac{b_n\varepsilon}{2}\right\} \quad(\mbox{ by the definition of } \widetilde{X}_k^{\prime\prime}) \\
&\subset \bigcup_{k=1}^n \{X_k > b_n \} \bigcup \left\{\sum_{k=1}^nY_k > \frac{3b_n\varepsilon}{8} \right\} \qquad (\mbox{ by } \eqref{e31}) \\
&\subset \bigcup_{k=1}^n \{X_k > b_n \} \bigcup \left\{\left|\sum_{k=1}^n(Y_k- {\mathbb E}Y_k)\right| + \sum_{k=1}^n {\mathbb E}Y_k > \frac{3b_n\varepsilon}{8} \right\}\\
&\subset \bigcup_{k=1}^n \{X_k > b_n \} \bigcup \left\{\left|\sum_{k=1}^n(Y_k- {\mathbb E}Y_k)\right| > \frac{b_n\varepsilon}{4}\right\} \qquad (\mbox{ by } \eqref{e32}). 
\end{align*}
The above statement holds when $n$ is sufficiently large, because (3.1) and (3.2) hold as $n \to \infty$. However, this does not affect the subsequent proof. Hence
\begin{align*}
H_4 & \leq \sum_{n=1}^{\infty} {\mathbb P}\left(X > b_n\right) + \sum_{n=1}^{\infty} \frac{1}{n} {\mathbb P}\left(\left|\sum_{k=1}^n\left(Y_k-{\mathbb E}Y_k\right)\right| > \frac{b_n\varepsilon}{4}\right) \\
&\hateq H_5 + H_6.
\end{align*}
We obtain directly that $H_5<\infty$ from \eqref{e213}. By Markov's inequality, Lemma \ref{l32} and Lemma \ref{l33},
\begin{align*}
H_6 & \leq C \sum_{n=1}^{\infty} \frac{1}{nb_n^2} \sum_{k=1}^n {\mathbb E}Y_k^2\\
    & \leq C \sum_{n=1}^{\infty} \frac{1}{nb_n^2} \sum_{k=1}^n {\mathbb E}X_k^2 I (X_k\leq b_n) + C\sum_{n=1}^{\infty} \frac{1}{n}\sum_{k=1}^n {\mathbb P}(X_k > b_n) \\
    & \leq C \sum_{n=1}^{\infty} \frac{1}{b_n^2} {\mathbb E}X^2 I(X\leq b_n) + C\sum_{n=1}^{\infty}{\mathbb P}(X > b_n) \\
    & \hateq H_7+H_8.
\end{align*}
By \eqref{e213} obtain $H_8<\infty$. Note that the condition $b_n/n^{\eta}\uparrow\infty$ implies 
\[ \sum_{n=i}^{\infty}\frac{1}{b_n^2}\leq \frac{i^{2\eta}}{b_i^2}\sum_{n=i}^{\infty}\frac{1}{n^{2\eta}}\leq\frac{2^{2\eta-1}}{2\eta-1}\frac{i}{b_i^2},\]
then by similar arguments as in the proof of $I_3<\infty$, we have
\begin{align*}
H_7 & = C\sum_{i=1}^{\infty} {\mathbb E}X^2I(b_{i-1}<X\leq b_i) \sum_{n=i}^{\infty}\frac{1}{b_n^2} \\
    & \leq C\sum_{i=1}^{\infty} \frac{i}{b_i^2}{\mathbb E}X^2I(b_{i-1}<X\leq b_i) \\
    & \leq C\sum_{i=1}^{\infty} i{\mathbb P}(b_{i-1}<X\leq b_i) \leq C\sum_{n=1}^{\infty} {\mathbb P}(X > b_n) <\infty.
\end{align*}

Next we will prove $H_2<\infty$. Observing that
\begin{align*}
H_2 & \leq \sum_{n=1}^{\infty} \frac{1}{nb_n^{\theta}} \int_{b_n^{\theta}}^{\infty} {\mathbb P}\left(\max_{1\leq j\leq n} \left|\sum_{k=1}^j (\widetilde{X}_k^{\prime} - {\mathbb E} \widetilde{X}_k^{\prime}) \right| > \frac{t^{1/\theta}}{2}\right){\mathrm d}t \\
& \quad\;+ \sum_{n=1}^{\infty} \frac{1}{nb_n^{\theta}} \int_{b_n^{\theta}}^{\infty} {\mathbb P}\left(\max_{1\leq j\leq n} \left|\sum_{k=1}^j (\widetilde{X}_k^{\prime\prime} - {\mathbb E} \widetilde{X}_k^{\prime\prime})\right| > \frac{t^{1/\theta}}{2}\right){\mathrm d}t \\
& \hateq L_1 + L_2.
\end{align*}
By similar arguments as in the proof of $H_3<\infty$, we have
\begin{align*}
L_1 & \leq C\sum_{n=1}^{\infty} \frac{1}{nb_n^{\theta}} \int_{b_n^{\theta}}^{\infty} t^{-2/\theta}{\mathbb E}\left(\max_{1\leq j\leq n}\left|\sum_{k=1}^j(\widetilde{X}_k^{\prime} - {\mathbb E}\widetilde{X}_k^{\prime}) \right|\right)^2{\mathrm d}t \\
    & \leq C\sum_{n=1}^{\infty} \frac{1}{nb_n^2} \log^2n \sum_{k=1}^n {\mathbb E}(\widetilde{X}_k^{\prime})^2 \leq C\sum_{n=1}^{\infty} \frac{1}{n^{2\eta}} \log^2n < \infty.
\end{align*}
For all $t^{1/\theta}\geq b_n > b_n/n^{\eta}$, let
\[ Z_k=\left(X_k-\frac{b_n}{n^{\eta}}\right)I\left(\frac{b_n}{n^{\eta}}<X_k\leq t^{1/\theta}\right)+\left(t^{1/\theta}-\frac{b_n}{n^{\eta}}\right)I(X_k > t^{1/\theta}),\]
then $\widetilde{X}_k^{\prime\prime} = Z_k + (X_k - t^{1/\theta}) I(X_k > t^{1/\theta})$. It follows from \eqref{e212} that
\[ 0 \leq \max_{t\geq b_n^{\theta}}t^{-1/\theta} \sum_{k=1}^n {\mathbb E}\widetilde{X}_k^{\prime\prime} \leq \frac{n}{b_n}{\mathbb E}XI\left(X > \frac{b_n}{n^{\eta}}\right) \rightarrow 0 \mbox{ as } n \rightarrow\infty \] 
and 
\[ 0 \leq \max_{t\geq b_n^{\theta}} t^{-1/\theta} \sum_{k=1}^n {\mathbb E} Z_k\leq \frac{n}{b_n}{\mathbb E}XI\left(X > \frac{b_n}{n^{\eta}}\right)\rightarrow 0 \mbox{ as } n\rightarrow \infty.\] 
Therefore, by similar arguments as in the proof of $H_4<\infty$, we have
\[ \left\{\max_{1\leq j\leq n} \left|\sum_{k=1}^j \left(\widetilde{X}_k^{\prime\prime} - {\mathbb E}\widetilde{X}_k^{\prime\prime}\right)\right| > \frac{t^{1/\theta}}{2}\right\} \subset \bigcup_{k=1}^n \{X_k > t^{1/\theta} \} \bigcup\left\{\left|\sum_{k=1}^n (Z_k-{\mathbb E} Z_k)\right| > \frac{t^{1/\theta}}{4} \right\}. \]
Then
\begin{align*}
L_2&\leq \sum_{n=1}^{\infty} \frac{1}{nb_n^{\theta}} \int_{b_n^{\theta}}^{\infty} {\mathbb P} \left(\bigcup_{k=1}^n\left\{X_k > t^{1/\theta}\right\} \right) {\mathrm d}t + \sum_{n=1}^{\infty} \frac{1}{nb_n^{\theta}} \int_{b_n^{\theta}}^{\infty} {\mathbb P} \left(\left|\sum_{k=1}^n(Z_k-{\mathbb E}Z_k) \right| > \frac{t^{1/\theta}}{4}\right){\mathrm d}t\\
&\hateq L_3+L_4.
\end{align*}
By similar arguments as in the proof of $J_3<\infty$, we have
\begin{eqnarray*}
L_3&\leq&\sum_{n=1}^{\infty}\frac{1}{b_n^{\theta}}\int_{b_n^{\theta}}^{\infty}{\mathbb P}\left(X > t^{1/\theta}\right){\mathrm d}t\\
&\leq&\sum_{n=1}^{\infty}\frac{1}{b_n^{\theta}}{\mathbb E}X^{\theta}I(X > b_n)\leq C\sum_{n=1}^{\infty}{\mathbb P}(X > b_n)<\infty.
\end{eqnarray*}
By Markov's inequality, Lemma \ref{l32} and Lemma \ref{l33},
\begin{align*}
L_4 & \leq C \sum_{n=1}^{\infty} \frac{1}{nb_n^{\theta}} \int_{b_n^{\theta}}^{\infty} t^{-2/\theta}{\mathbb E}\left(\sum_{k=1}^n(Z_k - {\mathbb E}Z_k)\right)^2{\mathrm d}t \\
    & \leq C \sum_{n=1}^{\infty} \frac{1}{b_n^{\theta}}  \int_{b_n^{\theta}}^{\infty} t^{-2/\theta}{\mathbb E}X^2I(X\leq t^{1/\theta}){\mathrm d}t + C \sum_{n=1}^{\infty} \frac{1}{b_n^{\theta}} \int_{b_n^{\theta}}^{\infty} {\mathbb P}(X > t^{1/\theta}) {\mathrm d}t \\
    & = C \sum_{n=1}^{\infty} \frac{1}{b_n^{\theta}} \int_{b_n^{\theta}}^{\infty} t^{-2/\theta} {\mathbb E}X^2 I(X\leq b_n) {\mathrm d}t + C \sum_{n=1}^{\infty} \frac{1}{b_n^{\theta}} \int_{b_n^{\theta}}^{\infty} t^{-2/\theta}{\mathbb E}X^2I(b_n<X\leq t^{1/\theta}) {\mathrm d}t \\
    & \quad\;+ C\sum_{n=1}^{\infty} \frac{1}{b_n^{\theta}} \int_{b_n^{\theta}}^{\infty} {\mathbb P}(X > t^{1/\theta}) {\mathrm d}t \\
    & \hateq L_5 + L_6 + L_7.
\end{align*}
By similar arguments as in the proof of $L_3<\infty$, we have $L_7<\infty$. By similar arguments as in the proof of $H_7<\infty$, we have 
\[ L_5\leq C\sum_{n=1}^{\infty} \frac{1}{b_n^2} {\mathbb E}X^2I(X\leq b_n) < \infty.\] 
By similar arguments as in the proof of $J_6<\infty$ and $L_3<\infty$, we have
\[ L_6 \leq C \sum_{n=1}^{\infty} \frac{1}{b_n^{\theta}}{\mathbb E}X^{\theta}I(X > b_n) < \infty.\hspace{2cm} \Box\] 

\noindent{\bf Proof of Corollary \ref{c23}.} 
Take $b_n=n^{1/p}$ for $n\ge1$, and set $b_0=0$. Since $1/2<\eta<1/p$, we have $b_n/n^{\eta}=n^{1/p-\eta}\uparrow\infty$ and
$b_{n+1}/b_n=((n+1)/n)^{1/p}=O(1)$. Also, for $0<\theta<p$,
\[
b_n^{\theta}\sum_{i=1}^{n}\frac{1}{b_i^{\theta}}
=n^{\theta/p}\sum_{i=1}^{n}i^{-\theta/p}\le\frac{n}{1-\theta/p}=O(n).
\]
Thus \eqref{e211} holds. Since ${\mathbb E}|X|^p<\infty$ is equivalent to $\sum_{n=1}^{\infty}{\mathbb P}(|X|>n^{1/p})<\infty$,
\eqref{e213} holds, and \eqref{e212} is exactly the assumed condition \eqref{e215}
\[
{\mathbb E}|X|I(|X|>n^{1/p-\eta})=o(n^{1/p-1}),
\]
because $b_n/n^{\eta}=n^{1/p-\eta}$ and $b_n/n=n^{1/p-1}$. Hence all the conditions of
Theorem \ref{t23} are satisfied, and \eqref{e216} follows.

In particular, all the above verifications remain valid for the case $p=1$. Indeed, for $p=1$ one has $b_n=n$, and the
above requirements reduce to $0<\theta<1$ and $1/2<\eta<1$; then
\[
\frac{b_n}{n^{\eta}}=n^{1-\eta}\uparrow\infty,\quad
\frac{b_{n+1}}{b_n}=\frac{n+1}{n}=O(1),\quad
b_n^{\theta}\sum_{i=1}^{n}\frac{1}{b_i^{\theta}}
=n^{\theta}\sum_{i=1}^{n}i^{-\theta}\le\frac{n}{1-\theta}=O(n).
\]
Condition \eqref{e213} becomes $\sum_{n=1}^{\infty}{\mathbb P}(|X|>n)<\infty$, which is equivalent to
${\mathbb E}|X|<\infty$, and condition \eqref{e212} becomes ${\mathbb E}|X|I(|X|>n^{1-\eta})=o(1)$, which holds
automatically since $n^{1-\eta}\to\infty$ and ${\mathbb E}|X|<\infty$. Thus, for $p=1$, the
hypotheses of Corollary \ref{c23} reduce to ${\mathbb E}|X|<\infty$ together with $0<\theta<1$, and
\eqref{e216} reads
\[
\sum_{n=1}^{\infty}\frac{1}{n^{1+\theta}}
{\mathbb E}\left\{\max_{1\le j\le n}\left|\sum_{k=1}^{j}(X_k-{\mathbb E}X_k)\right|-\varepsilon n\right\}_{+}^{\theta}
<\infty,\quad\text{for all }\varepsilon>0.
\]

\section*{Acknowledgments}
The authors are very grateful to the referee for carefully reading the manuscript
and for providing some valuable comments and suggestions which led to improvements
in the paper. The research of Y. Wu was supported by the Natural Science Foundation of Anhui Educational Committee (KJ2014A255-2025), the scientific research project of Tongling University (2024tlxykj01), the scientific research and innovation team for Dependent Statistical Models and Analysis \& Control of Stochastic Systems of Tongling University. 

\rfne
\rf{1}{Lehmann, E. L., 1966. Some concepts of dependence. Ann. Math. Statist., 37, 1137-1153.}
\rf{2}{Joag-Dev, K., Proschan, F., 1983. Negative association of random variables with applications. Ann. Statist., 11(1), 286-295.}
\rf{3}{Newman, C. M., 1984. Asymptotic independence and limit theorems for positively and negatively dependent random variables. In:Tong, Y.L(Ed.) Statistics and Probability. 5, 127-140 (Inst. Math. Statist. Hayward, C.A.).}
\rf{4}{Sung, S. H., 2013. On the strong law of large numbers for pairwise i.i.d. random variables with general moment conditions. Statist. Probab. Lett., 83(9), 1963–1968.}
\rf{5}{Liao Y., Rosalsky, A., 2013. Some strong laws for normed weighted sums of stochastically dominated Banach space valued random elements irrespective of their joint distributions. Stoch. Anal. Appl., 31(3), 427-439.}
\rf{6}{Shen A. T., Zhang Y., Volodin, A., 2014. On the strong convergence and complete convergence for pairwise NQD random variables. Abstr. Appl. Anal., 2014, 1–7.}
\rf{7}{Xiao J., Qiu D. H., 2020. On the convergence for PNQD sequences with general moment conditions. Appl. Math. J. Chinese Univ., 35(2), 184-192.}
\rf{8}{Chen P. Y., Sung, S. H., 2016. On the strong laws of large numbers for weighted sums of random variables. Statist. Probab. Lett., 118, 87-93.}
\rf{9}{Miao Y., Shi J., Yu Z., 2022. On the complete convergence and strong law for dependent random variables with general moment conditions. Acta Math. Hung., 168, 425–442.}
\rf{10}{Shi J.N, Yu Z.H, Miao Y., 2024. On the strong laws of large numbers for pairwise NQD random variables, Commun. Stat. - Theory Methods, 53(13), 4745-4754}
\rf{11}{Hsu, P. L., Robbins, H., 1947. Complete convergence and the law of large numbers. Proc. Natl. Acad. Sci., 33, 25-31.}
\rf{12}{Erdős, P., 1949. On a theorem of Hsu and Robbins. Ann. Math. Statist., 20, 286-291.}
\rf{13}{Baum, L.E., Katz, M., 1965. Convergence rates in the law of large numbers. Trans. Amer. Math. Soc., 120, 108-123.}
\rf{14}{Chow, Y. S., 1988. On the rate of moment complete convergence of sample sums and extremes. Bulletin of the Bull. Inst. Math. Academia Sinica., 16, 177-201.}
\rf{15}{Huang H. W., Wang D. C., Wu Q. Y., Zhang Q. X., 2011. A note on the complete convergence for sequences of pairwise NQD random variables. J. Inequal. Appl., 2011, 92.}
\rf{16}{Wu Y. F., Hu T.-C., 2025. Jajte-type strong limit theorem for pairwise negatively quadrant dependent random variables, Commun. Stat. - Theory Methods, 54(3), 747-756.}
\rf{17}{Wu Q. Y., 2002. Convergence properties of pairwise NQD random sequences. Acta Math. Sin., Engl. Ser., 45, 617-624 (in Chinese).}

\end{document}